\RequirePackage{fix-cm}
\documentclass[smallextended]{svjour3}       
\usepackage{float}
\smartqed  
\usepackage{graphicx}
\usepackage[utf8]{inputenc} 
\usepackage[T1]{fontenc}    
\usepackage{lmodern}
\usepackage{hyperref}       
\usepackage{url}            
\usepackage{booktabs}       
\usepackage{amsfonts}       
\usepackage{amsmath}        
\usepackage[caption=false]{subfig}    
\DeclareMathOperator{\Aut}{Aut}
 
\usepackage[capitalise]{cleveref}
\usepackage{thmtools}
\DeclareMathOperator{\PAut}{PAut}
\usepackage{calc}           
\usepackage{csquotes}       
\usepackage{nicefrac}       

\crefname{question}{Question}{Questions}

\let\oldproof\proof
\let\oldendproof\endproof
\renewenvironment{proof}{\oldproof}{\oldendproof\qed}

\newtheorem{openquestion}{Open Question}
\usepackage{microtype}      
\usepackage{enumitem}
\newcommand{\citet}[2]{#1~\cite{#2}}

\usepackage{doi}
\usepackage{tikz}
\usepackage{listings}
\usepackage{textcomp}    
\usepackage{upquote}     
\usepackage{algorithm}
\usepackage{algpseudocode}
\usepackage[dvipsnames]{xcolor} 

\lstdefinelanguage{Julia}{
    keywords={
        abstract, baremodule, begin, break, catch, const, continue, do, else, elseif,
        end, export, finally, for, function, global, if, immutable, import, in, let,
        local, macro, module, quote, return, struct, type, using, where, while,
        true, false, nothing, missing, NaN, Inf, UndefInitializer
    },
    morekeywords={
        println, print, display, show, typeof, eltype, length, size, reshape,
        zeros, ones, rand, randn, fill, copy, deepcopy,
        Int, Float64, String, Bool, Array, Vector, Matrix, Dict, Set, Tuple,
        @show, @assert, @test, @time, @eval, @inferred, @allocated, @code_llvm,
        @code_native, @info, @warn, @error, @debug, @assert, @static, @inline,
        @noinline, @generated, @kwdef, @async, @sync, @spawn, @threads, @time,
        @btime, @benchmark, @profile, @profile_code, @profile_memory
    },
}

\definecolor{codegreen}{rgb}{0,0.6,0}
\definecolor{codegray}{rgb}{0.5,0.5,0.5}
\definecolor{codepurple}{rgb}{0.58,0,0.82}
\definecolor{backcolour}{rgb}{0.95,0.95,0.92}

\lstdefinestyle{julia}{
    backgroundcolor=\color{backcolour},   
    commentstyle=\color{codegreen},
    keywordstyle=\color{magenta},
    numberstyle=\tiny\color{codegray},
    stringstyle=\color{codepurple},
    basicstyle=\ttfamily\footnotesize,
    breakatwhitespace=false,         
    breaklines=true,                 
    captionpos=b,                    
    keepspaces=true,                 
    numbers=left,                    
    numbersep=5pt,                  
    showspaces=false,                
    showstringspaces=false,
    showtabs=false,                  
    tabsize=2,
    language=Julia
}

\usepackage{epigraph}
\usepackage{rotating}

\makeatletter\def\makeheadbox{}\makeatother 

\begin{document}

\title{Maximal asymmetric depth of graphs}

\author{Tatiana Jajcayov\'{a} \href{https://orcid.org/0009-0005-0265-4133}{\includegraphics[scale=0.06]{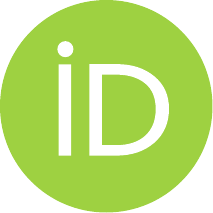}}
\and
J\'{a}n Pastorek$^{ \star}$\thanks{$^{\star}$Corresponding author.} \href{https://orcid.org/0000-0001-8237-1275}{\includegraphics[scale=0.06]{orcid.pdf}}
}

\institute{
    T. Jajcayov\'{a} \and J. Pastorek \at
    Comenius University, Bratislava, Slovakia \\
    \email{\{tatiana.jajcayova, jan.pastorek\}@fmph.uniba.sk}
}
\date{Received: date / Accepted: date}

\maketitle

\begin{abstract}
While it is well-established that almost all graphs are asymmetric, possessing no non-trivial global automorphisms, all graphs contain local symmetries in the form of isomorphisms between induced subgraphs, known as partial automorphisms. This paper investigates the extent of these local symmetries in asymmetric graphs through the concepts of asymmetric depth and symmetry level defined through the rank of the largest nontrivial partial automorphism. We establish new tight bounds for the asymmetric depth and the symmetry level of any simple graph $\Gamma$ of order $n$. We further demonstrate that any graph achieving these bounds must be a strongly regular graph with parameters $(n,\frac{n-1}{2},\frac{n-5}{4},\frac{n-1}{4})$ also known as a \textit{conference graph}. 
We identified an asymmetric conference graph on 37 vertices that attains these bounds, thereby proving their tightness. We also show that it is a graph of the smallest possible order that attains the bounds. Furthermore, we restate the bounds in terms of the number of edges, which yields stronger bounds for sparse graphs.
\keywords{symmetry of graphs \and asymmetric graphs \and partial automorphisms \and strongly regular graphs}
\subclass{05C25 \and 05C35 \and 05C60 \and 05E30 \and 20M18}
\end{abstract}

\section{Introduction}

\textbf{Motivation.} It is known that almost all graphs are \textit{asymmetric} \cite{erdosAsymmetricGraphs1963}, i.e., having no nontrivial `global' automorphisms. Particularly striking is that Kim, Sudakov and Vu \cite{kimAsymmetryRandomRegular2002} showed that also almost all regular graphs are asymmetric since regular graphs include the most symmetric examples, such as vertex-transitive graphs. 

Taking the opposite point of view, if one starts with a graphical regular representation (a vertex-transitive Cayley graph whose automorphism group acts regularly on the vertices) and deletes a single vertex, the resulting graph is asymmetric. Note that the distorted graph obtained this way still has many \textit{partial automorphisms} - isomorphisms between induced subgraphs. Moreover, it contains many \textit{pseudo-similar} vertices \cite{kocayGraphsGroupsPseudosimilar1984} which are distinct vertices $u, v \in V(\Gamma)$ such that induced subgraphs $\Gamma-u$, $\Gamma-v$ are isomorphic despite $u$ and $v$ belonging to different orbits of the automorphism group of $\Gamma$ \cite{godsilConstructingGraphsPairs1982}. Such an isomorphism  is a partial automorphism of $\Gamma$ that does not extend to a total automorphism. These observations suggest that the line between symmetric and asymmetric objects is surprisingly thin. 

The interplay between global structure and local substructure is central to the famous Graph Reconstruction Conjecture of Ulam and Kelly introduced in 1957 in \cite{kelly1957congruence}, which states that any simple graph on $n \geq 3$ vertices can be uniquely identified, up to isomorphism, from the multiset of all its vertex induced subgraphs on $n-1$ vertices. It is known that almost all graphs are reconstructible which was proved using the fact that asymptotically most graphs with $n$ vertices have all its big enough induced subgraphs asymmetric and mutually non-isomorphic \cite{mullerProbabilisticReconstructionSubgraphs1976}. A significant impediment to this conjecture is the existence of pseudo-similar vertices \cite{godsilConstructingGraphsPairs1982}. For more details on this conjecture, see surveys in \cite{hararySurveyReconstructionConjecture1974,bondyGraphReconstructionSurvey1977}.

Then, there is Babai's breakthrough quasipolynomial time algorithm for Graph Isomorphism Problem (GI) \cite{babaiGraphIsomorphismQuasipolynomial2016,helfgottGraphIsomorphismsQuasipolynomial2017} utilizing $O(\log(n))$-dimensional Weisfeiler-Leman algorithm, which is an iterative procedure that starts with partial automorphisms of certain rank and aggregates local neighbourhood information to approximate orbits of the automorphism group of a graph. Babai himself has argued that a full resolution of the GI requires a deeper understanding of local structures. Indeed, partial automorphisms may offer a pathway to improved complexity bounds. Gal et al. \cite{galComputingPartialSolutions1999} established that an oracle capable of outputting polynomial numbers of "large" partial maps (on $\epsilon n$ vertices), where at least one extends to a total isomorphism, allows for a deterministic GI algorithm in $n^{O(\log n)}$ time. Similar results relating partial and complete solutions have been obtained by Grosse et al. \cite{grosseRelatingPartialComplete2001} and for the Graph Asymmetry Problem, which asks whether a given graph is asymmetric and which is polynomially equivalent to GI, by Nagoya \cite{nagoyaComputingGraphAutomorphism2009}.

Beyond these results, a variety of combinatorial and extremal classes of asymmetric graphs and asymmetric hypergraphs have been studied. These works include extremal results on minimal, maximal and strong asymmetry \cite{spencerMaximalAsymmetryGraphs1976,quintasExtremaConcerningAsymmetric1967,schweitzerMinimalAsymmetricGraphs2017,lepovicStronglyAsymmetricGraphs1995}, robustly asymmetric and robustly self-ordered graphs \cite{goldreichRobustlySelfOrderedGraphs2021,goldreichRobustSelforderingLocal2025,odonnellHardnessRobustGraph2014} within the context of expander graphs in theoretical computer science, and recent extensions of minimal asymmetric graphs to minimal asymmetric hypergraphs \cite{jiangAsymmetricHypergraphs2021,bohnertNoteAsymmetricHypergraphs2024,jiangMinimalAsymmetricHypergraphs2024}. Most relevant to our investigation is the concept of \textit{minimal asymmetry}. A graph $\Gamma$ is minimal asymmetric if it is asymmetric, yet every proper induced subgraph on at least two vertices possesses non-trivial automorphisms which are partial automorphisms of $\Gamma$. Resolving a conjecture from 1988 by Ne\v{s}et\v{r}il, Schweitzer and Schweitzer \cite{schweitzerMinimalAsymmetricGraphs2017} proved there are exactly 18 such finite graphs.

These historical lines of inquiry--reconstruction, algorithmic isomorphism, and extremal combinatorics--converge on the significance of studying partial automorphisms. In this work, we study the extent of local symmetries in asymmetric \textit{simple} graphs through the concept of asymmetric depth and symmetry level defined via the rank of the largest nontrivial partial automorphism which is motivated by an algebraic structure formed by the set of all partial automorphisms together with composition and inverses of partial maps.

\vspace{0.2cm}

\textbf{Preliminaries.} A \emph{partial permutation} of $X$ is a bijective mapping \(\varphi\colon A \to B\) from a subset \(A \subseteq X\) onto a subset \(B \subseteq X\). We call \(A\) the \emph{domain} of \(\varphi\) (denoted \(\operatorname{dom}(\varphi)\)) and \(B\) the \emph{range} of \(\varphi\) (denoted \(\operatorname{ran}(\varphi)\)). The \emph{rank} of a partial permutation is the size of its domain. For a subset \(S \subseteq \operatorname{dom}(\varphi)\), we denote the restriction of \(\varphi\) to \(S\) by \(\varphi_{|S}\). The set of all partial permutations on \(X\), closed under composition and inversion of partial maps, forms the \emph{symmetric inverse monoid} on \(X\). For more details on the theory of symmetric inverse monoids, see \cite{lipscombSymmetricInverseSemigroups1996}.

A \textit{partial automorphism} $\varphi$ of a graph $\Gamma$ is an isomorphism between any induced subgraphs of $\Gamma$. Every partial automorphism of a graph is a partial permutation on the set of its vertices that preserves adjacencies and non-adjacencies. Some of the basic results on partial automorphisms can be found in \cite{Gal2023,cingelPartialSymmetriesSymmetry2023,cingelDolneOhraniceniaMaximalnej2024,cingelPartialAutomorphismsLevel2024}. The set of all partial automorphisms of a graph $\Gamma$ together with the operations of partial composition and partial
inverse of partial maps, forms an inverse monoid, called \textit{partial automorphism inverse monoid} and denoted as \(\PAut(\Gamma)\). Any partial automorphism inverse monoid of a graph is an inverse submonoid of the symmetric inverse monoid on the set of vertices. 

Partial automorphism inverse monoids were fully characterized for graphs in \cite{jajcay_inverse_2021}. The following results from their paper show that \(\PAut(\Gamma)\) encodes the local structure of $\Gamma$ in a natural way. We briefly recall a relevant part of their characterization.

The internal structure of inverse monoids is elegantly described by the so called \emph{Green's relations}, which are five equivalence relations that partition the monoid. Of particular importance for partial automorphism inverse monoids of graphs is the \emph{$\mathcal{D}$-relation}. Jajcay, Jajcayová, Szakács and Szendrei \cite{jajcay_inverse_2021} proved that two partial automorphisms of a graph are in the same $\mathcal{D}$-class if and only if the graphs induced by their domains are isomorphic. For more details on Green's relations and the structure of inverse monoids, we refer the reader to \cite{lawsonInverseSemigroupsTheory1998}.  

The authors proved that for any graph $\Gamma$, and $\varphi_1,\varphi_2 \in \operatorname{PAut}(\Gamma)$, $D_{\varphi_1} \leq D_{\varphi_2}$, (that is, there exist partial permutations $\phi, \theta \in \operatorname{PAut}(\Gamma)$ such that $\varphi_1 = \phi \varphi_2 \theta$) if and only if $\Gamma\left[\operatorname{dom}(\varphi_1) \right]$ is isomorphic to an induced subgraph $\Gamma\left[\operatorname{dom}(\varphi_2)\right]$. The minimum element is the $\mathcal{D}$-class of partial permutation of rank 0. The maximum element is the $\mathcal{D}$-class of rank $|V(\Gamma)|$ partial permutations, which are thus total permutations and form an automorphism group of $\Gamma$, $\Aut{(\Gamma)}$.

Note that taking the complement of a graph $\Gamma$ nicely preserves the partial automorphism inverse monoid, that is, $\PAut(\Gamma) \cong \PAut(\Gamma^C)$ \cite{jajcay_inverse_2021}.

The partial automorphism monoid of graph $\Gamma$, $\mathrm{PAut}(\Gamma)$, is a complex algebraic structure that contains the automorphism group of $\Gamma$, $\mathrm{Aut}(\Gamma)$), automorphism group of any of its induced subgraphs and also all isomorphisms between induced subgraphs. As an example, we show a schema of a partial automorphism inverse monoid of a graph in \Cref{fig:initial_graph} in Appendix~\ref{appendix:images} or with more details in \cite{jajcay_inverse_2021}. This complexity makes computing the entire partial automorphism monoid a computationally intensive task even for moderately sized graphs.

However, we want to study asymmetric graphs. One can observe that if we know in advance that the input graph is asymmetric and has no nontrivial partial automorphisms of rank greater than $k$, then we can say quite a lot about the structure of the monoid above that rank. Every $\mathcal{D}$-class of rank higher than $k$ will be trivial, that is containing only trivial identity partial permutation on that domain. Therefore, there is a maximum number of $\mathcal{D}$-classes at each rank higher than $k$ because all induced subgraphs of order $k$ would be pairwise non-isomorphic, and therefore there would be a $\mathcal{D}$-class corresponding to every isomorphism type of induced subgraph of order $k$.  

In \cite{cingelPartialSymmetriesSymmetry2023} and \cite{cingelPartialAutomorphismsLevel2024} the following concepts were introduced for the feasible study of partial automorphism inverse monoids of asymmetric graphs.

\begin{definition}[\em Asymmetric depth]
    Let $\Gamma$ be a graph of order $n \geq 2$, and let $k$ be the largest positive integer for which $\Gamma$ admits a nontrivial partial automorphism 
    $\varphi$ of rank $k$. The \textit{asymmetric depth} of $\; \Gamma$ is $d(\Gamma) := {n - k}$.
\end{definition}

For instance, if a graph $\Gamma$ has $d(\Gamma) = 3$, it means that every induced subgraph of order 
higher than $n-2$ is asymmetric, and all induced subgraphs of order higher than $n-2$ are mutually non-isomorphic.

\begin{definition}[\em Symmetry level]
    Let $\Gamma$ be a graph of order $n \geq 2$, and let $k$ be the largest positive integer for which $\Gamma$ admits a nontrivial partial automorphism 
    $\varphi$ of rank $k$. The \textit{symmetry level} of $\; \Gamma$ is the ratio $S(\Gamma) := \frac{k}{n}$.
\end{definition}

Let $k$ be the largest rank of a nontrivial partial automorphism of $\Gamma$. Since \(
d(\Gamma) = n-k = n(1-S(\Gamma))
\), we will freely switch between the formulations in terms of $S(\Gamma)$ and $d(\Gamma)$.

Any asymmetric graph $\Gamma$ on 6 vertices has $d(\Gamma) = 1,S(\Gamma) = \frac{5}{6}$ since there are no smaller asymmetric graphs. By the result of \cite{schweitzerMinimalAsymmetricGraphs2017}, there are precisely 18 minimally asymmetric graphs, i.e., asymmetric graphs whose every induced subgraph has a nontrivial automorphism. All of these graphs have asymmetric depth equal to 1. The smallest asymmetric 3-regular graph, Frucht's graph $\Gamma$, on 12 vertices has $d(\Gamma) = 2$, or $S(\Gamma) = \frac{10}{12} $. In other words, Frucht's graph has no isomorphic copies of induced subgraphs of order 11 and each of its induced subgraphs of order 11 is asymmetric.

In \cite{cingelPartialSymmetriesSymmetry2023}, the authors posed the following question that we solve in this paper.

\begin{question}[\cite{cingelPartialSymmetriesSymmetry2023}]~\label{q:bound}
What is the minimal level of symmetry of a graph $\Gamma$ of order $n$ as a function of $n$?
\end{question}

Earlier lower bounds on the symmetry level were substantially weaker: \(S(\Gamma)\ge \frac{\log_{\sqrt{2}} n}{n}\) in \cite{cingelPartialSymmetriesSymmetry2023} and \(S(\Gamma)\ge \tfrac{1}{3}\) in \text{\cite{cingelDolneOhraniceniaMaximalnej2024}}. Or equivalently and correspondingly,
\(d(\Gamma) \leq n - \log_{\sqrt{2}}n\) in \cite{cingelPartialSymmetriesSymmetry2023} and \(d(\Gamma) \leq \frac{2}{3}n\) in \cite{cingelDolneOhraniceniaMaximalnej2024}. On the constructive side, small asymmetric examples with relatively small symmetry level appear in \cite{Gal2023,cingelPartialAutomorphismsLevel2024}, but none attain or even come close to thresholds that we prove in this paper. 


\vspace{0.2cm}
\textbf{Our main contributions.}
\begin{itemize}[leftmargin=2em]
  \item \textbf{General bound and sparsity.} In \Cref{t:general-bound}, we prove that every $n$-vertex simple graph $\Gamma$ admits a nontrivial partial automorphism on more than half of its vertices:
  
  \begin{align*} S(\Gamma)  \geq \frac{n+1}{2n}\quad\text{equivalently}\quad d(\Gamma)\le \tfrac{n-1}{2}.
  \end{align*}
  
  \item \textbf{Equality characterization.} In \Cref{t:conference-graphs}, we show that equality in the general bound forces strong regularity:
  
  \begin{align*}
    &d( \Gamma)=\tfrac{n-1}{2} \text{ if and only if } \\
    &\Gamma \text{ is strongly regular with parameters }\!\left(n,\tfrac{n-1}{2},\tfrac{n-5}{4},\tfrac{n-1}{4}\right)
  \end{align*}
  \item \textbf{Tightness.} We computed asymmetric depth of a strongly regular graph on $37$ vertices attaining the general bounds (\Cref{t:graph_attaining_bound}). Thus, we have solved \Cref{q:bound} posed in \cite{cingelPartialSymmetriesSymmetry2023}.
  \item \textbf{Minimality.} We confirmed that no graph of smaller odd order attains the bound (\Cref{t:minimal_graph}).
  \item \textbf{Sparse graphs.} A reformulation of the general bound using the number of edges in \Cref{c:special_bound}, yields sharper bounds for sparse graphs (\Cref{t:edge_bound}).
\end{itemize}

This paper is organized as follows. In Section~\ref{sec:lowerbound}, we prove the general bounds. In Section~\ref{sec:extremal} we prove the characterization, and we describe the example achieving general bounds. In the same section, we also prove that it is of the smallest possible order achieving these bounds. In  Section~\ref{sec:computation}, we describe details of the computational experiments that led to these results. In Section~\ref{sec:sparse_graphs} we improve the general bounds for sparse graphs. The appendix contains the code and proof of correctness of our algorithm.

\section{Minimal level of symmetry of asymmetric graphs}\label{sec:lowerbound}

In this section, we will address \Cref{q:bound} by improving the lower bound  
to $S(\Gamma) \geq  \frac{n+1}{2n}$ or equivalently to $d(\Gamma) \leq \frac{n-1}{2}$ for graphs of order $n$. 

Let $\Gamma$ be a finite simple graph of order $n \geq 2$, 
$ V(\Gamma) = \{ u_1,u_2,\ldots,u_n \} $, let $u_i$ and $u_j$ be
two distinct vertices of $\Gamma$, and let $\varphi$ be the partial map mapping the subset of vertices of $V(\Gamma)$ not contained in the symmetric 
difference of the neighborhoods $ N(u_i) \Delta N(u_j)$ of $u_i$ and $u_j$ in $\Gamma$
onto itself by swapping $u_i$ and $u_j$, $ \varphi(u_i) = u_j $ and $ \varphi(u_j)=u_i $, and fixing all vertices of $\Gamma$ distinct from $u_i$ and $u_j$ and not contained in the symmetric difference $ N(u_i) \Delta N(u_j)$, $ \varphi(u_l) = u_l $, for all $u_l \in V(\Gamma) - (N(u_i) \Delta N(u_j)) - \{ u_i,u_j \} $.
It is easy to see that $\varphi$ is a partial automorphism of $\Gamma$ of rank $ |V(\Gamma) - (N(u_i) \Delta N(u_j)) | $.
Denoting the cardinality of the symmetric difference of the neighborhoods of vertices $u_i$ and $u_j$ by $\Delta_{ij}$ 
allows us now to derive the first (and in some sense, the most general) lower bound on the symmetry level of $\Gamma$
that will serve as the basis of our forthcoming arguments:
\begin{equation}\label{basic-ineq}
S(\Gamma) \geq \frac{n - \min_{1 \leq i < j \leq n} \{ \Delta_{ij} \}}{n} = 1 - \frac{\min_{1 \leq i < j \leq n} \{ \Delta_{ij} \} }{n},
\end{equation}
where the minimum is taken over all pairs of distinct vertices $u_i,u_j \in V(\Gamma) $. We note that this is equivalent to 

\begin{equation}
    d(\Gamma) \leq \min_{1 \leq i < j \leq n} \{ \Delta_{ij} \}  
\end{equation}

Using the notation introduced and mimicking a proof from Erd\H{o}s \& R\'{e}nyi \cite{erdosAsymmetricGraphs1963} yields now the following. 

\begin{theorem}\label{t:general-bound}
For any simple graph $\Gamma$ of order $n \geq 2 $, symmetry level $S(\Gamma)$ and asymmetric depth $d(\Gamma)$ satisfy 
\[ S(\Gamma) \geq \frac{n+1}{2n}   \quad \text{ and } \quad  
    d(\Gamma) \leq \frac{n-1}{2} \]
\end{theorem}

\begin{proof} Let $\Gamma$ be a simple graph of order $n$. Using inequality \eqref{basic-ineq} together with the obvious fact that 
\begin{equation}\label{temp0} \hskip -0.5cm \min_{1 \leq i < j \leq n} \{ \Delta_{ij} \} \leq \mathop{\mathrm{avg}}_{1 \leq i < j \leq n} \{ \Delta_{ij} \} = \frac{\sum_{1 \leq i < j \leq n} \Delta_{ij}}{\frac{n(n-1)}{2}}, 
\end{equation}
yields 
\begin{equation}\label{temp1}
S(\Gamma) \geq 
1 - \frac{2\sum_{1 \leq i < j \leq n} \Delta_{ij}}{n^2(n-1)} .
\end{equation}
Next, we use the following fact. The sum $\sum_{1 \leq i < j \leq n} \Delta_{ij}$ is equal to the number of ordered triples $(v_{i},v_{j},v_{l})$ of vertices in $\Gamma$ such that
$\Gamma$ contains the edge $\{ v_{i},v_{l} \}$ but does not contain $\{ v_{j},v_{l}\}$, 
$ 1 \leq i \neq j \leq n $. Note that each of such triples consists of a vertex $v_l$ together with one of its
neighbors and one of its `non-neighbors'. This implies that the number of such triples containing $v_l$ is equal to $ n_{l} (n-1-n_{l})$. Hence,
\begin{equation}\label{temp}
\sum_{1 \leq i < j \leq n} \Delta_{ij} = \sum_{l=1}^n n_{l} (n-1-n_{l}) , 
\end{equation}
and therefore 
\begin{equation}\label{n_l}
S(\Gamma) \geq 1 - \frac{2 \sum_{l=1}^n n_{l} (n-1-n_{l})}{n^2(n-1)} .
\end{equation}
Taking advantage of another simple algebraic identity:
\[ n_{l}(n-1-n_{l}) = \left(\frac{n-1}{2}\right)^{2}-\left( n_{l} - \frac{n-1}{2} \right)^{2} , \] we obtain
\begin{eqnarray*}
S(\Gamma) \geq 1 - \frac{2 \sum_{l=1}^n (\frac{n-1}{2})^{2}-\left( n_{l} - \frac{n-1}{2} \right)^{2}}{n^2(n-1)} \geq \\
1 - \frac{2 \sum_{l=1}^n (\frac{n-1}{2})^{2}}{n^2(n-1)} = 1 - \frac{n\frac{(n-1)^2}{2}}{n^2(n-1)} = 1 - \frac{n-1}{2n} \geq \frac{n+1}{2n}.
\end{eqnarray*}
Stated through the lens of asymmetric depth, it is equivalent to  
\[d(\Gamma) \leq \frac{n-1}{2}.\]
\end{proof}

We can see that only graphs of odd order can attain this bound precisely. Therefore, the bound can be distinguished into odd and even case as follows: 

\begin{equation}~\label{eq:asym_depth_max_cases}
d (\Gamma) \leq 
\begin{cases}
\frac{n-1}{2} & \text{for odd } n, \\[6pt]
\frac{n}{2} - 1 & \text{for even }n.
\end{cases}
\end{equation}

\section{Graphs attaining the bounds}~\label{sec:extremal}

In this section, we show that to attain the general bound proved in Theorem~\ref{t:general-bound}, the graph $\Gamma$ must be strongly regular with specific parameters. 
We prove that the general bound is tight by finding a graph attaining this new bound in \Cref{t:graph_attaining_bound} and we show it is of the smallest possible order to attain this bound for odd case in \Cref{t:minimal_graph}.

In \cite{Gal2023}, G\'{a}l found graphs of order $14$ and asymmetric depth equal to $4$. Then, \cite{cingelPartialAutomorphismsLevel2024} found a graph on $13$ vertices with slightly bigger asymmetric depth of $4$. We note that computer searches yielded many asymmetric graphs of order $n$ with asymmetric depth equal to $\min_{1 \leq i < j \leq n} \{ \Delta_{ij} \}$, i.e., graphs whose symmetry level matches the trivial lower bound in \eqref{basic-ineq}. Despite considerable computational effort, graph with asymmetric depth close to $\frac{n-1}{2}$ was not found. 

As is clear from the proof of \cref{t:general-bound}, every graph having $d(\Gamma)= \frac{n-1}{2}$ must attain the bound in \Cref{basic-ineq}. In particular, every pair $u,v$ of vertices of $\Gamma$ has to satisfy the following equation 
\begin{equation}~\label{eq:sym_diff}
|N(u) \Delta N(v)| = \frac{n-1}{2}
\end{equation} 
for any two vertices $u,v$. Bollob\'{a}s \cite{bollobasRandomGraphs2001} mentions in Section 9.4 that conference graphs satisfy \Cref{eq:sym_diff} for any pair of vertices $u,v$. Conference graphs are strongly regular graph with certain parameters.

A graph $\Gamma$ on $n$ vertices is \emph{strongly regular} if it is regular for some $k$ and for any two adjacent vertices $u$ and $v$, the number of common neighbors is a constant $\lambda$, and for any two non-adjacent vertices $u$ and $v$, the number of common neighbors is a constant $\mu$. In other words, $\Gamma$ is a strongly regular graph with parameters $(n,k,\lambda,\mu)$.

It is known in the literature that strongly regular graphs satisfy $(n-k-1)\mu =k(k-\lambda -1)$ \cite{brouwerDistanceRegularGraphs1989}. Strongly regular graphs with parameters $(n,\frac{n-1}{2},\frac{n-5}{4},\frac{n-1}{4})$ are called \textit{conference graphs}. Moreover, it was established that conference graphs exist if and only if order $n$ is 1 (modulo 4) and a sum of two squares \cite{brouwerDistanceRegularGraphs1989}. 


\begin{theorem}~\label{t:conference-graphs}
    Every graph $\Gamma$ attaining the bounds in \cref{t:general-bound} is a conference graph.
\end{theorem}

\begin{proof}

We first prove that any graph $\Gamma$ with $d(\Gamma)= \frac{n-1}{2}$ is regular. Since $d(\Gamma) = \frac{n-1}{2}$, the inequalities presented in the proof of \Cref{t:general-bound}, 
\[
d(\Gamma) \le \min_{1 \leq i < j \leq n} \{ \Delta_{ij} \} \leq \mathop{\mathrm{avg}}_{1 \leq i < j \leq n}  \{ \Delta_{ij} \} \leq \frac{n-1}{2}
,\] must all be equalities. Hence
\[
\min_{1 \leq i < j \leq n} \{ \Delta_{ij} \} = \mathop{\mathrm{avg}}_{1 \leq i < j \leq n}  \{ \Delta_{ij} \} = \frac{n-1}{2},
\]
which implies that $\Delta_{ij} = \frac{n-1}{2}$ for every pair of distinct vertices $u_i,u_j$.

To make \Cref{temp} attain its maximum, every summand has to be maximized. For a fixed $n$ function $f(n_l) =n_l(n-1-n_l)$ is concave quadratic, and is maximized at $n_l = \frac{n-1}{2}$. This proves the graph is regular with $k= \frac{n-1}{2}$.

Now, we prove that the graph $\Gamma$ has to be strongly regular with parameters $(n,\frac{n-1}{2},\frac{n-5}{4},\frac{n-1}{4})$. We know that the graph is regular with $k= \frac{n-1}{2}$ and so for any two adjacent vertices $u,v$ \[
|N(u) \Delta N(v)| = 2k - 2\lambda - 2 = \frac{n-1}{2} 
.\] Thus, $\lambda  = \frac{n-5}{4}$.

For any two non-adjacent vertices $u,v$ \[
|N(u) \Delta N(v)| = 2k - 2\mu= \frac{n-1}{2} 
.\] Thus, $\mu=  \frac{n-1}{4}$.
\end{proof}

The next natural question is if such highly asymmetric conference graphs exist. There is a complete list of all conference graphs smaller than 37 vertices and Spence \cite{Spence_ConfTwoGraphs} provides lists of these graphs. The following \Cref{tab:conference_graphs} summarizes numbers of (asymmetric) conference graphs.

\begin{table}[h]
    \centering
    \begin{tabular}{l *{7}{c}} 
        \toprule 
        $n$ & 5 & 9 & 13 & 17 & 25 & 29 & 37 \\
        \midrule 
        \# & 1 & 1 & 1 & 1 & 15 & 41 & $\geq 6760$ \\
        \# asymmetric & 0 & 0 & 0 & 0 & 2 & 18 & $\geq 6726$ \\
        \bottomrule 
    \end{tabular}
    \vspace{0.5cm}
    \caption{Number of (asymmetric) conference graphs on small graph orders from \cite{Spence_ConfTwoGraphs,mckayClassificationRegularTwographs}. Note that the characterization is possibly incomplete for conference graphs of order $37$ which is indicated in the table by $\geq$.}
    \label{tab:conference_graphs}
\end{table}

Before we confirm existence of conference graphs that attain the bounds, we need to state some observations from the theory of partial automorphisms. For any partial automorphism $\varphi$, we will denote by $\mathrm{supp}(\varphi)$ the set of all vertices which are moved by $\varphi$, that is, $\mathrm{supp}(\varphi) := \{ v \in dom(\varphi) \; | \; \varphi(v)  \neq v \}$.
The following observations are needed for the proof of \Cref{t:graph_attaining_bound}. We used these observations to significantly reduce brute-force computations. Firstly, recall that every restriction of a partial automorphism $\varphi$ of a graph $\Gamma$ is a partial automorphism of $\Gamma$. Now informally speaking, the following lemma says that if there was a \textit{nontrivial} partial automorphism $\varphi$, then there must be at least one \textit{nontrivial} partial automorphism of smaller rank that is restriction of $\varphi$.

\begin{lemma}\label{lemma:pa_restriction}
Let $\varphi$ be a nontrivial partial automorphism of a graph $\Gamma$ with $\mathrm{rank}(\varphi) \ge 2$. 
Then, for every nonempty subset 
$W \subseteq \mathrm{supp}(\varphi) \cap \mathrm{dom}(\varphi)$ 
and every $X \subseteq \mathrm{dom}(\varphi)$, 
the restriction $\varphi_{|S}$ with $S = W \cup X$ 
is a nontrivial partial automorphism of $\Gamma$.
\end{lemma}

\begin{proof}
Let $W \subseteq \mathrm{supp}(\varphi) \cap \mathrm{dom}(\varphi)$ be a nonempty set.  
For any $X \subseteq \mathrm{dom}(\varphi)$, define $S = W \cup X$.  
The restriction $\varphi_{|S}$ is a partial automorphism of $\Gamma$ that acts nontrivially on $S$, since $\varphi$ acts nontrivially on $W$.
\end{proof}
    
In the following theorem, we show that there is a graph that attains bounds in \Cref{t:general-bound}. Instead of looking at a messy picture of this highly asymmetric graph, we represent it in a machine-readable graph6 string format. Graph6 string format is a common way to store graphs compactly for further computational use. We also uploaded the graph to House of Graphs database to \url{https://houseofgraphs.org/graphs/53690}. 

\begin{theorem}~\label{t:graph_attaining_bound}
The graph $\Gamma$ on $37$ vertices with the following graph6 string representation attains the bounds in \Cref{t:general-bound}.

\lstdefinelanguage{graph6}{}
\begin{lstlisting}[language=graph6]
d~~vVB`pTErceQcmqK[YlafME|CLLZHTTWplTc[ie[ViMopRcqpQwNHhFyIqMXirMFJXKuBtFXipSmPdYozKkiVpbIxWcm`UclwXcmjLOjFRpIsl
\end{lstlisting}
\end{theorem}

\begin{proof}
By \Cref{basic-ineq}, this graph possesses a partial automorphism of rank $k = 19$. From \Cref{lemma:pa_restriction} we know that if a nontrivial partial automorphism of higher rank were to exist, then at least one of its restrictions would also constitute a nontrivial partial automorphism at rank 20. Consequently, to check if the asymmetric depth is equal to  $18$, we restricted our search to induced subgraphs of order $n-(k + 1)=20$. With brute-force Algorithm~\ref{algo:asym_depth} by setting $start\_depth =17$, we checked that $d(\Gamma)=18$.
\end{proof}

Recall that the partial automorphism inverse monoid of any graph $\Gamma$ is isomorphic to the partial automorphism inverse monoid of its complement $\Gamma^C$, that is, $\PAut(\Gamma) \cong \PAut(\Gamma^C)$ \cite{jajcay_inverse_2021}. Consequently, $d(\Gamma) = d(\Gamma^C)$. Moreover, computation using \texttt{nauty} package shows that graph $\Gamma$ in \Cref{t:graph_attaining_bound} is not isomorphic to its complement $\Gamma^C$. Therefore, we get the following corollary.

\begin{corollary}
Complement of a graph $\Gamma$ from \Cref{t:graph_attaining_bound}, $\Gamma^C$, attains the bounds in \Cref{t:general-bound} and is not isomorphic to $\Gamma$.
\end{corollary}

We used computers to check if the graphs we found are of the smallest possible order.

\begin{theorem}~\label{t:minimal_graph}
The graph $\Gamma$ from \Cref{t:graph_attaining_bound} and its complement with $37$ vertices are of the smallest possible order that attain the bounds in \Cref{t:general-bound}.
\end{theorem}

\begin{proof}
Since Theorem~\ref{t:conference-graphs} shows any extremal graph must be a conference graph. All conference graphs smaller than $37$ vertices are known \cite{mckayClassificationRegularTwographs,Spence_ConfTwoGraphs}. With Algorithm~\ref{algo:asym_depth}  we checked all asymmetric conference graphs on $5,9,13,17,25,29$ vertices and we found no smaller asymmetric conference graph attaining bounds in \cref{t:general-bound}.
\end{proof}

Let us look on what happens for graphs of even order. We observe that the induced subgraphs of order 36 of the graph $\Gamma$ from \Cref{t:graph_attaining_bound} and its complement $\Gamma^C$ attain the even-order version of the bound. Taking the set of all induced subgraphs of order 36 of $\Gamma$ and $\Gamma^C$, yields the set of 37 and 37 asymmetric and pairwise non-isomorphic graphs of order 36 that attain the bound for the even case in \Cref{eq:asym_depth_max_cases}, having asymmetric depth of 17. 

    
\begin{corollary}
There is a set of 74 asymmetric pairwise-nonisomorphic graphs on 36 vertices that have asymmetric depth of 17 attaining the bound for the even case in \Cref{eq:asym_depth_max_cases}
\end{corollary}

\begin{proof}
    Take the graph $\Gamma$ from \Cref{t:graph_attaining_bound} on $n=37$ vertices with asymmetric depth equal to $d(\Gamma) = 18$. Take any induced subgraph of $\Gamma$ of order $n-1$, $\Gamma_v$. Suppose $d(\Gamma_v) \neq 17$. By \Cref{eq:asym_depth_max_cases}, it cannot have more, therefore $d(\Gamma_v) \leq 16$ and  $k_{max}(\Gamma_v) \geq 20$. Since all partial automorphisms of induced subgraph of $\Gamma_v$ are also partial automorphisms of $\Gamma$, $d(\Gamma)  \leq 37 - k_{max}(\Gamma_v) \leq 17$, which is a contradiction.

    The same argument yields another set of 37 asymmetric pairwise non-isomorphic graphs for $\Gamma^C$. 

    Using \texttt{nauty}, we checked that no graph from the first set is isomorphic to any from the second set.
\end{proof}

Note that this does not prove that 36 is the smallest possible order for the even case.  

\section{Computational experiments}~\label{sec:computation}

\textbf{Dataset.} All the asymmetric conference graphs of order $37$ that we considered arise as descendants of \textit{regular two-graphs} -- equivalence classes of Seidel matrices under Seidel switching (see \cite{mckayClassificationRegularTwographs}). Let $A$ and $B$ be the Seidel adjacency matrices ($-1$ for adjacency, $+1$ for non-adjacency of vertices and 0 on diagonal) of two graphs $\Gamma_1$ and $\Gamma_2$
on the same vertex set. Then $\Gamma_1$ and $\Gamma_2$ are said to be switching equivalent if there exists a diagonal matrix $D$ with
entries $\pm 1$, such that $DAD = B$. In other words, graphs are switching equivalent if one can be obtained from the other by a sequence of switchings of vertices. To switch using a vertex, identify that vertex. If the chosen vertex was not connected to any another vertex, then connect them. If that vertex was connect to any other vertex, disconnect it. An equivalence class of graphs under switching is called a switching class. For $n=37$, there are 191 classes in the database of \cite{Spence_ConfTwoGraphs}, each class has a representative graph in adjacency matrix representation listed. 

Due to heavy demand on space and time for computing asymmetric depth of a graph, we computed asymmetric depth on all asymmetric representatives of 191 Seidel switching classes; altogether, there were 173 asymmetric representatives. Note that the Seidel switch can change the asymmetric depth. This choice was made arbitrarily to get a manageable number of graphs with the intuition that perhaps switching a small number of vertices does not change the partial automorphism inverse monoid very much. This subset sits within the documented number of $6760$ strongly regular graphs with parameters $(37,18,8,9)$ reported in \cite{Spence_ConfTwoGraphs}. 

\textbf{Computational results.} Among the 173 representatives, we confirmed one graph with $d(\Gamma)=18$. 120 candidates were dismissed because the automorphism group of some of their induced subgraphs of big enough order was nontrivial. In addition, we found 52 graphs with repeated 64-bit hash values but whose all induced subgraphs of order $19$ are asymmetric; these cases remain unresolved--they may be genuine isomorphic duplicates or accidental 64-bit hash collisions.

\textbf{Space requirements.} To determine whether a representative achieves the ``desired'' asymmetric depth $d(\Gamma)=\tfrac{n-1}{2}=18$ for $n=37$, we must, among other checks, detect duplicate canonical forms among induced subgraphs of order $20$. This entails computing and grouping

$$
\binom{37}{20}=15{,}905{,}368{,}710
$$

canonical hashes. With 64-bit canonical hash computed by \texttt{nauty}, storing all hashes simultaneously would require

$$
15{,}905{,}368{,}710 \times 64 \text{ bits}
\approx 127.2 \text{ GB}
$$
of RAM which turns out to be a computationally intensive task. Using longer hashes was not an option for us due to the very large RAM requirements.

\textbf{Collision risk} (64-bit hashing). Let $k$ denote the number of items being hashed. Under uniform hashing, the worst-case expected number of accidental collisions among $k$ distinct items based on birthday-paradox principle is

$$
\mathbb{E} \approx \frac{k(k-1)}{2\cdot 2^{64}}.
$$

If we pessimistically take $k=\binom{37}{20}$ which is the number we need to get asymmetric depth equal to 18, then $\mathbb{E}\approx 6.857$ and the probability of at least one collision is $p\approx 1-e^{-\mathbb{E}}\approx 0.998948$. This means that we were quite lucky to find a graph attaining the bounds. 
With deterministic canonicalization, hashing can only introduce false positives (non-isomorphic induced subgraphs sharing the same 64-bit hash value); it cannot introduce false negatives, since isomorphic induced subgraphs have identical canonical forms and therefore identical hashes by construction.

\textbf{Implementation and resource constraints.} We computed canonical hashes and automorphism group sizes using \texttt{nauty} $2.8.9$ package in programming language \textsc{Julia} $1.11$. The workload ran on high-performance computing (HPC) cluster with two compute nodes. Each node was equipped with Intel Xeon Gold 6226R operating at 2.9 GHz (3.9 GHz Turbo) with 32 cores, 32 threads and 768 GB RAM. Over five weeks, this corresponds to roughly

\begin{align*}
2 \text{ nodes}\times 32 \text{ threads}\times 5 \text{ weeks}\times 168 \text{ h/week}
&= 53{,}760 \text{ thread-hours}
\\ & \approx 6 \text{ core-years}.
\end{align*}

\textbf{Correctness.} Since some of the results of this paper rely on the outcomes of algorithms, it is very important to take extra measures to ensure that algorithms were implemented correctly. Since the algorithms we use are checking with brute force for all possible partial automorphisms of given ranks, correctness and completeness of the algorithms are immediate and described in Appendix~\ref{appendix:section:algorithm}. Despite this, since the implementation of these algorithms rely on packages computing isomorphisms, for sanity check, we also implemented different versions of the same algorithm using different packages for checking isomorphisms, \texttt{nauty} and \texttt{NetworkX VF2}, in two different languages, \textsc{Julia} and \textsc{Python}, respectively. These algorithms were always in agreement with each other. Moreover, we utilized unit tests for small graphs that we also checked by hand. To verify that the graph $\Gamma$ from \Cref{t:graph_attaining_bound} indeed attains the bounds, we rerun our experiment just for this one graph with a different 128-bit hash function and the results confirm that $d(\Gamma)=18$. 

\section{Sparse graphs}~\label{sec:sparse_graphs}

Next, we observe that it is possible to obtain another formulation of \Cref{t:general-bound} which allows us to get stronger bounds for sparse graphs. Let $n_i$ denote the degree of the $i$-th vertex of $\Gamma$, and let $ n_{ij}$ denote the cardinality of $ N(u_i) \cap N(u_j)$, the set of shared neighbors of $ u_i $ and $u_j $. Using this notation, it is easy
to see that
\begin{equation}\label{Delta}
\Delta_{ij} = n_{i} + n_{j} - 2n_{ij} - 2\delta_{ij}, 
\end{equation}
for all $ 1 \leq i \neq j \leq n $, where $\delta_{ij} = 1$ if $u_i$ and $u_j$ are distinct and adjacent, and $\delta_{ij} = 0 $
otherwise. Then if we denote by $s$ the size (the number of edges) of $ \Gamma $,

\begin{eqnarray*}
\sum_{1 \leq i < j \leq n} \Delta_{ij} = \\ \sum_{1 \leq i < j \leq n} (n_i + n_j) - 2 \cdot \sum_{1 \leq i < j \leq n} n_{ij} - 2 \cdot \sum_{1 \leq i < j \leq n} 
\delta_{ij} \leq \\
(n-1)\sum_{1 \leq k \leq n} n_k - 2 \sum_{l=1}^n \binom{n_l}{2} - 2s  = \\
2s(n-1) - \sum_{l=1}^n n_l(n_l-1) - 2s = 2s(n-2) -  \sum_{l=1}^n (n_l^2 - n_l ) = \\
\end{eqnarray*}

\vskip -5mm
\begin{equation}\label{temp2}
2s(n-2) -  \sum_{l=1}^n n_l^2 +  \sum_{l=1}^n n_l   = 2s(n-2) -  \sum_{l=1}^n n_l^2 + 2s = 2s(n-1) -  \sum_{l=1}^n n_l^2.
\end{equation}

Based on the above, we obtain the following corollary.

\begin{corollary}\label{c:special_bound}
For any simple graph $\Gamma$ of order $n \geq 2 $ and size $s$, 
\begin{align*}
&S(\Gamma) \geq 1 - \frac{4s(n-1) -  2\sum_{l=1}^n n_l^2}{n^2(n-1)} \geq 1 - \frac{4s(n-1) -  8s^2/n}{n^2(n-1)} \quad\text{ and } \quad \\ &d(\Gamma)\;\le\;\frac{4s}{\,n\,}\;-\;\frac{8s^2}{n^2(n-1)}.
\end{align*} 
\end{corollary}
\begin{proof}
Returning to the inequality \eqref{temp1} and substituting the identity \eqref{temp2} yields the first inequality for $S(\Gamma)$.   

Now, we use the Cauchy-Schwarz inequality to bound the sum of squares in \Cref{temp2}, $\sum_{l=1}^n n_l^2 \ge \dfrac{(\sum_{l=1}^n n_l)^2}{n}$. Together with the handshaking theorem, $\sum_{l=1}^n n_l =2s$, we obtain the following equation which proves the second inequality for $S(\Gamma)$.

\begin{equation}\label{cauchy}
2s(n-1) -  \sum_{l=1}^n n_l^2 \leq 2s(n-1) - \frac{(\sum_{l=1}^n n_l )^2}{n}  = 2s(n-1) - \frac{4s^2}{n}   
\end{equation}

By returning to \Cref{temp0} and substituting \Cref{cauchy}, we can state the same result through the lens of asymmetric depth.
\end{proof}

Based on \Cref{c:special_bound}, we observe that we can get stronger bounds for symmetry level and asymmetric depth of graphs with bounded number of edges. From now on we will express bounds only in terms of asymmetric depth.

\begin{corollary}\label{c:planar}
For any simple planar graph $\Gamma$ of order $n \geq 2 $ and size $s$, \[
d(\Gamma) \le\;\frac{12n-24}{\,n\,}\;-\;\frac{8(3n-6)^2}{n^2(n-1)} = 12 - \Theta(1/n)
\]
\end{corollary}

\begin{proof}
Bound for asymmetric depth in 
\Cref{c:special_bound} is increasing in $s$ for $s\le n(n-1)/4$. Taking this bound and using the basic fact that $s \leq 3n -6$ for planar graphs and expanding in $1 / n$ yields the result.   
\end{proof}

Note that for any planar asymmetric graph on $n=6$ vertices, its asymmetric depth is 1 as there are no smaller asymmetric graphs, and there are several asymmetric planar graphs on 6 vertices attaining bound in \Cref{c:planar} if we round down. We generated all asymmetric planar graphs up to 10 vertices using \texttt{nauty}. We also ran experiments on all asymmetric planar graphs on the largest database of graphs, House of Graphs \cite{coolsaet2023house}. However, we did not find any other examples of planar graphs of higher order than 6 which attain this bound. This suggests that this bound can be improved for planar graphs.

We can generalize the bound from planar graphs as follows. 

\begin{theorem}~\label{t:edge_bound}
Let $\Gamma=(V,E)$ be a simple graph on $n\ge 2$ vertices and $s$ edges.
If $s\le c\,n-\beta$ for some constants $c>0$, $\beta\ge 0$, then
\[
d(\Gamma)\;\le\;\frac{4(cn-\beta)}{\,n\,}\;-\;\frac{8(cn-\beta)^2}{n^2(n-1)}
\;=\;4c\;-\;\Theta\!\Bigl(\frac{1}{n}\Bigr)
.\]
\end{theorem}

\begin{proof}
 Bound for asymmetric depth in \Cref{c:special_bound} is increasing in $s$ for $s\le n(n-1)/4$. Substituting $s \leq c n - \beta$ yields the first inequality. Expanding in $1/n$ gives $4c-\Theta(1/n)$.
\end{proof}

\section{Concluding remarks}

It is perhaps surprising that graphs that achieve maximum asymmetry through the concept of asymmetric depth are strongly regular. The results in this paper make the gap between regularity and global symmetry particularly striking: there are highly regular graphs that are, in the sense of asymmetric depth, maximally asymmetric.

Graphs achieving this maximum asymmetric depth have very interesting partial automorphism inverse monoids. Every $\mathcal{D}$-class of rank higher than $(n-1)/2$ is trivial, that is containing only trivial identity partial permutation on that domain. Consequently, natural partial order has a maximum number of $\mathcal{D}$-classes at each rank higher than $(n-1)/2$ because all induced subgraphs of order $k$ are pairwise non-isomorphic, and therefore there is a $\mathcal{D}$-class corresponding to every isomorphism type of induced subgraph of order higher than $(n-1)/2$. Note that we do not know how many $\mathcal{D}$-classes such graphs have below rank $(n-1)/2$, and so it is possible that there are graphs whose partial automorphism inverse monoids have more $\mathcal{D}$-classes in total. In our future work, we want to study these partial automorphism inverse monoids.

As we noted in \Cref{sec:computation}, we checked 173 asymmetric conference graphs of order $37$. There are 52 candidates out of those 173 where duplicate hashes, collisions were detected, but they still can be false positives. To avoid collisions almost completely, adopting hashes with more bits would make accidental collisions negligible at this scale but significantly raise RAM requirement.

The specific number of asymmetric conference graphs of order $37$ is not yet conclusive \cite{mckayClassificationRegularTwographs}. There are at least $6553+52$ asymmetric conference graphs of order $37$ whose asymmetric depth has not been determined. It would be interesting to find out if the graph we found is a unique example achieving this bound, or unique among graphs of order $37$. In general, it would be interesting to find out how rare conference graphs attaining the bounds are.

Since \Cref{t:conference-graphs} and \Cref{t:minimal_graph} work only for a graph of odd order, we pose the following question. 

\begin{openquestion}
    Among even orders of graphs, is $36$ the smallest order for which there exists a graph $\Gamma$ on $n$ vertices with $d(\Gamma)=\frac{n}{2}-1$?   
\end{openquestion}

Considering that \Cref{t:edge_bound} gives a better bound than the general one for sparse graphs. 

\begin{openquestion}
Are there sparse graphs that attain the bound in \Cref{t:edge_bound}?
\end{openquestion}

\begin{acknowledgements}

This work was supported in part through the Comenius University in Bratislava CLARA@UNIBA.SK high-performance computing facilities, services, and staff expertise of the Center for Information Technology. In particular, we utilized two compute nodes with 32 threads, Intel Xeon Gold 6226R, and 768GB RAM for 5 weeks of computations, approximately 6 CPU years. More information about the cluster can be found at \url{https://uniba.sk/en/HPC-Clara}.

\end{acknowledgements}

\newenvironment{genericsection}[1]{%
  \par\addvspace{17pt}%
  \small\rmfamily
  \trivlist
  \item[\hskip\labelsep\bfseries #1]%
}{%
  \endtrivlist\addvspace{6pt}%
}

\begin{genericsection}{Data Availability}

Code, logs and data related to this paper are made publicly available at
\url{https://github.com/JanPastorek/asymmetric_depth_bound.git}. All explicitly mentioned graphs in this paper are also made available at House of Graphs database \cite{coolsaet2023house} by searching
for the term “asymmetric depth”.

\end{genericsection}

\bibliographystyle{spmpsci} 

\bibliography{references}

\section*{Statements and Declarations}

\begin{genericsection}{Funding}
Both authors are supported by \textit{Agent\'{u}ra na podporu v\'{y}skumu a v\'{y}voja} (APVV grant SK-AT-23-0019) and by \textit{Vedeck\'{a} grantov\'{a} agent\'{u}ra} (VEGA grant 1/0437/23). The first author is also supported by \textit{Agent\'{u}ra na podporu v\'{y}skumu a v\'{y}voja} (APVV-23-0076).

\end{genericsection}

\begin{genericsection}{Conflict of interest}   

The authors declare that they have no conflict of interest.
\end{genericsection}

\begin{genericsection}{Author Contributions}
The second author contributed to the study conception and design, wrote the first manuscript, performed data collection and analysis. All authors commented on previous versions of the manuscript. All authors read and approved the final manuscript.
\end{genericsection}

\appendix~\label{appendix}
\section*{Appendix}

\section{Images}~\label{appendix:images}

\begin{figure}
  \centering

    \subfloat[At the top is a graph $\Gamma$ with four vertices labelled accordingly. The lines indicate the partial order of induced subgraphs of $\Gamma$.]{\label{fig:initial_graph-a}
    \centering
\includegraphics[width=0.35\linewidth]{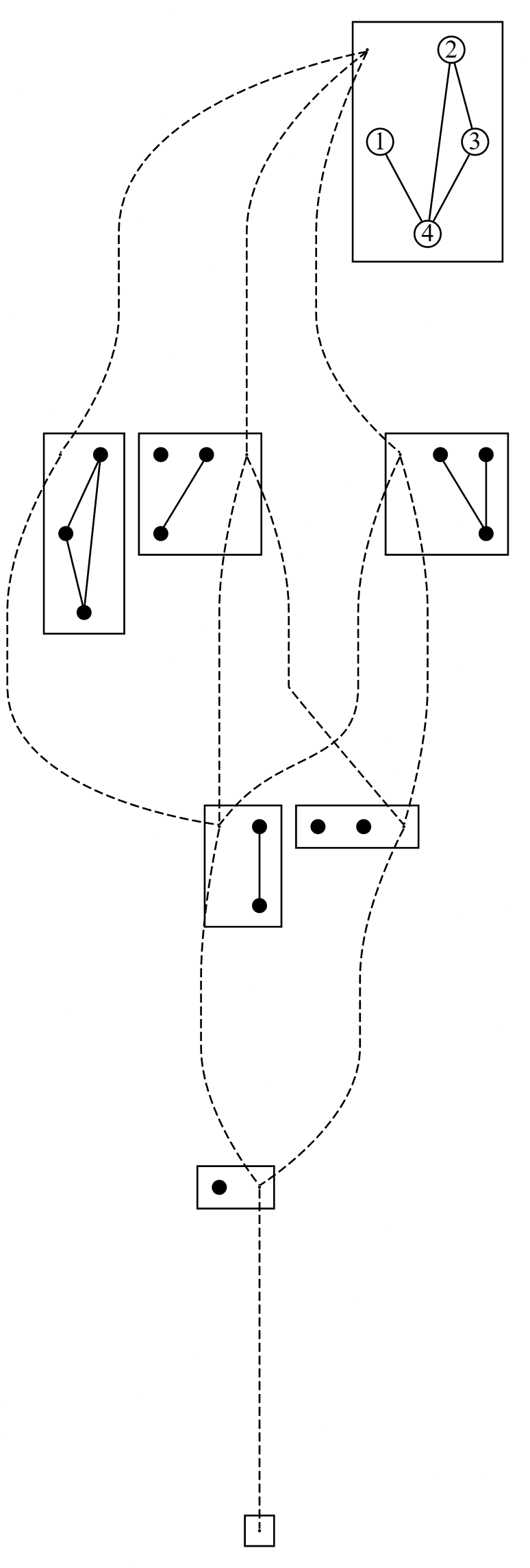}}
  \hfill
    \subfloat[The image shows a schema of partial automorphism inverse monoid of a graph $\Gamma$ shown in \Cref{fig:initial_graph-a}. Each egg-box corresponds to one $\mathcal{D}$-class that contains all partial automorphisms acting on the same isomorphism type of induced subgraphs. Rows correspond to domain sets and columns to image sets. Lines indicate the ordering of $D$-classes; diagonal cells describe automorphism groups of induced graphs. For instance, C2 is notation for cyclic group on two elements. Off-diagonal cells contain isomorphisms between induced subgraphs on the corresponding domains and images, which we do not display here as this would require us to introduce additional notation and it would make the schema chaotic; for a more faithful representation see \cite{jajcay_inverse_2021}.]{\label{fig:initial_graph-b}
    \centering
\includegraphics[width=0.6\linewidth]{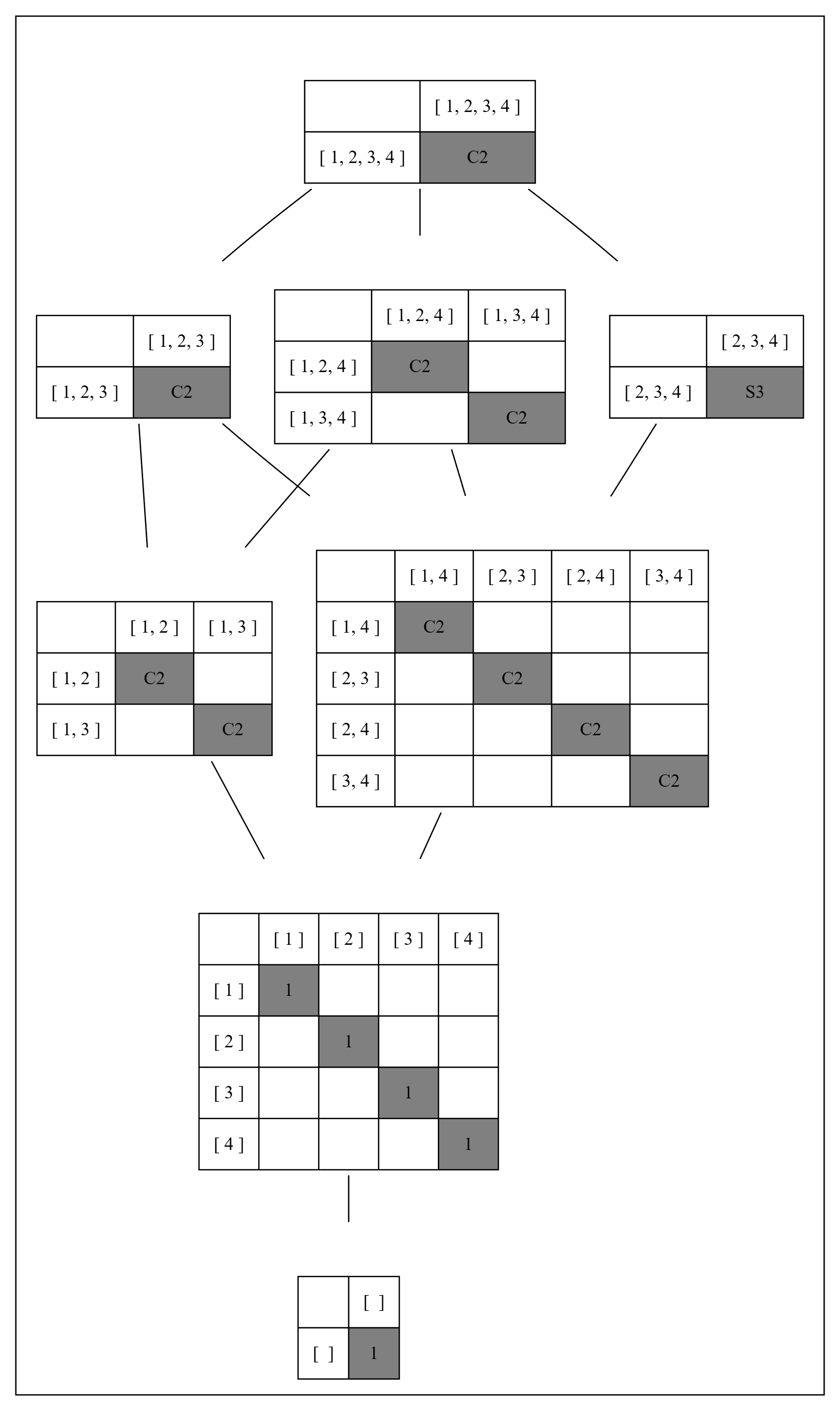}}
  \caption{Example of a graph $\Gamma$ and its $\PAut(\Gamma)$.}
  \label{fig:initial_graph}
\end{figure}

\section{Code}~\label{appendix:section:algorithm}

\renewcommand{\lstlistingname}{Algorithm}

\begin{lstlisting}[language=Julia, caption={Code in Julia with parallel thread execution for calculating asymmetric depth of a graph.}, label=algo:asym_depth]
function asymmetric_depth(g::NautyGraph,  
                                     end_depth::Int=typemax(Int), 
                                     start_depth::Int=1)
    global_table = zeros(UInt64, SIZE_HINT)
    next_pos    = Atomic{Int}(1)
    n = g.n_vertices
    nontrivial_partial_automorphism_detected = Atomic{Bool}(false)

    @inbounds for d in start_depth:end_depth
        for batch in Iterators.partition(combinations(1:n, n - d), BATCH_SIZE)
            Threads.@threads for comb in batch
                if nontrivial_partial_automorphism_detected[]
                    continue
                end
                @inbounds  begin
                    subg, _ = Graphs.induced_subgraph(g, comb)
                    groupsize, _, _, canon_hash_sub = NautyGraphs._nautyhash(subg)
                    if groupsize > 1
                        nontrivial_partial_automorphism_detected[] = true
                    else
                        local pos = atomic_add!(next_pos, 1)
                        global_table[pos] = canon_hash_sub
                    end
                end 
            end 
            if nontrivial_partial_automorphism_detected[]
                return d
            end
        end

        if !nontrivial_partial_automorphism_detected[]
            used = next_pos[]
            ThreadsX.sort!(view(global_table, 1:used))
            duplicates = check_duplicates(view(global_table, 1:used))
            if !isempty(duplicates)
                nontrivial_partial_automorphism_detected[] = true
            end
        end
        if nontrivial_partial_automorphism_detected[]
            return d
        end
    end
    return end_depth
end
\end{lstlisting}

We prove here the correctness and completeness of the algorithm.

\begin{lemma}[Witness characterization]\label{lem:witness}
Fix $k\in\{1,\dots,n\}$ and put $d:=n-k$. The graph $\Gamma$ admits a nontrivial partial automorphism of rank $k$ if and only if at least one of the following holds:
\begin{itemize}
  \item[(i)] there exists a $k$-subset $S\subseteq V(\Gamma)$ with $\lvert \Aut(\Gamma[S])\rvert>1$;
  \item[(ii)] there exist distinct $k$-subsets $S\neq T$ with $\Gamma[S]\cong \Gamma[T]$.
\end{itemize}
\end{lemma}

\begin{theorem}[Correctness and completeness of Algorithm~\ref{algo:asym_depth}]\label{thm:correct}
Let $d(\Gamma):=n-k^\star$ where $$k^\star=\max\{\,k:\Gamma\text{ has a nontrivial partial automorphism of rank }k\,\}.$$ 
Assume that for each fixed $k$ the routine (a) enumerates all $k$-subsets $S$, (b) correctly reports $\lvert\Aut(\Gamma[S])\rvert$, (c) computes a collision-free canonical representation for $\Gamma[S]$, and (d) at each depth $d$ the duplicate test is applied \emph{only} to the list of canonical forms of all $k=n-d$ induced subgraphs. Then:
\newlength{\mylabelwidth}
\settowidth{\mylabelwidth}{\textup{(Termination)}}
\begin{enumerate}[align=left, leftmargin=!, labelsep=.5em,
                  widest=\textup{(Minimality across depths)}]
\item[\textup{(Soundness at fixed depth)}] When the algorithm returns a value $d$, $\Gamma$ has a nontrivial partial automorphism of rank $n-d$.
\item[\textup{(Minimality across depths)}] If $\texttt{start\_depth}\le d(\Gamma)\le \texttt{end\_depth}$, the algorithm returns $d(\Gamma)$.
If $\texttt{start\_depth}>d(\Gamma)$, it returns $\texttt{start\_depth}$, which is the least depth $\ge\texttt{start\_depth}$ that admits a witness.
\item[\textup{(Termination)}] The algorithm terminates after finitely many iterations.
\end{enumerate}
\end{theorem}

\begin{proof}
Fix a depth $d$ and put $k:=n-d$. By Lemma~\ref{lem:witness}, there is a rank-$k$ witness if and only if either (i) some $k$-vertex induced subgraph has nontrivial automorphism group, or (ii) two \emph{distinct} $k$-vertex induced subgraphs are isomorphic.

The inner threaded loop starting at line 10 and 11 visits every $k$-subset $S$, forms $\Gamma[S]$, and:
\begin{itemize}
  \item if $\lvert\Aut(\Gamma[S])\rvert>1$, the routine sets the flag and returns $d$ immediately. This certifies (i), hence a rank-$k$ witness exists.
  \item otherwise it appends the canonical representation of $\Gamma[S]$ to the per-level buffer. After the loop finishes, the routine tests for duplicates among these canonical forms. By assumption (c)--(d), a duplicate occurs if and only if there are distinct $S\neq T$ with $\Gamma[S]\cong\Gamma[T]$, i.e., (ii) holds. In that case it returns $d$.
\end{itemize}
Thus the algorithm returns at depth $d$ if and only if $\Gamma$ has a rank-$k$ witness, proving \emph{soundness at fixed depth}.

For \emph{minimality}, note that if $k^\star$ is maximal, then by restriction (\Cref{lemma:pa_restriction}) every $k\le k^\star$ is also witnessed. Equivalently, writing depths $d=n-k$, witnesses exist for all $d\ge d(\Gamma)$ and for none of $d<d(\Gamma)$. Since the outer loop scans $d=\texttt{start\_depth},\texttt{start\_depth}+1,\dots$ in increasing order, the first depth at which a witness is found is exactly $d(\Gamma)$ provided $\texttt{start\_depth}\le d(\Gamma)\le \texttt{end\_depth}$; if $\texttt{start\_depth}>d(\Gamma)$, a witness already exists at $\texttt{start\_depth}$ by restriction, so the algorithm returns $\texttt{start\_depth}$.

For \emph{termination}, at each depth $d$ there are $\binom{n}{k}$ subsets, hence finitely many iterations. For $d>n$ the combination generator is empty. Therefore the outer loop finishes, returning at some $d\le n$ or at $\texttt{end\_depth}$.
\end{proof}

\begin{remark}[Implementation assumptions]
The proof uses: (1) a per-depth reset of the buffer and counter; (2) thread-safe unique writes (as in the code via atomics); (3) a barrier before the duplicate test; and (4) a collision-free canonical representation (e.g. canonical strings). Note that assumption (4) was not fully implemented in our experiments, because storing collision-free canonical representations (e.g.\ canonical strings) for all induced subgraphs would exceed available memory. Instead, we used 64-bit canonical hashes which have associated collision risk. Thus, it is possible to obtain false positives (non-isomorphic induced subgraphs might share the same hash value). 
\end{remark}

\end{document}